\documentclass[preprint,12pt]{elsarticle}

\usepackage[T1]{fontenc}
\usepackage{lmodern}
\usepackage{amsmath,amssymb,amsthm}
\usepackage[hidelinks]{hyperref}
\hypersetup{
  pdftitle={Line-transitive groups with socle PSL(3,q) on finite linear spaces},
  pdfauthor={Zhilin Zhang and Shenglin Zhou}
}
\journal{Finite Fields and Their Applications}

\newtheorem{theorem}{Theorem}[section]
\newtheorem{lemma}[theorem]{Lemma}
\newcommand{\F}{\mathbb F}
\newcommand{\Aut}{\operatorname{Aut}}
\newcommand{\Gal}{\operatorname{Gal}}
\newcommand{\Fix}{\operatorname{Fix}}
\newcommand{\diag}{\operatorname{diag}}
\newcommand{\GL}{\mathrm{GL}}
\newcommand{\SL}{\mathrm{SL}}
\newcommand{\PSL}{\mathrm{PSL}}
\newcommand{\PGL}{\mathrm{PGL}}
\newcommand{\PGU}{\mathrm{PGU}}
\newcommand{\PG}{\mathrm{PG}}
\newcommand{\doiurl}[1]{\unskip\vadjust{\nobreak}\newline\url{https://doi.org/#1}}

\begin{document}
\begin{frontmatter}

\title{Line-transitive groups with socle $\mathrm{PSL}_3(q)$
\mbox{on finite linear spaces}}

\author[a]{Zhilin Zhang\corref{cor1}\fnref{orcid}}
\ead{20241032@gdufe.edu.cn}
\author[b]{Shenglin Zhou\fnref{orcid2}}
\ead{slzhou@scut.edu.cn}

\cortext[cor1]{Corresponding author.}
\fntext[orcid]{ORCID for Zhilin Zhang: \url{https://orcid.org/0000-0002-7643-7845}.}
\fntext[orcid2]{ORCID for Shenglin Zhou: \url{https://orcid.org/0000-0003-4784-1803}.}

\address[a]{School of Statistics and Data Science, Guangdong University of
Finance and Economics, Guangzhou~510320, China}
\address[b]{School of Mathematics, South China University of Technology,
Guangzhou~510640, China}

\begin{abstract}
Let $G$ be a line-transitive almost simple automorphism group of a
nontrivial finite linear space, with socle $L=\PSL_3(q)$. Gill showed that
either the space is the Desarguesian projective plane $\PG(2,q)$ and $G$ is
doubly transitive on points, or a point stabilizer is isomorphic to
$\PSL_3(Q)$ for a proper subfield $\F_Q$ of $\F_q$. We exclude the second
case, so the classification is complete.
\end{abstract}


\end{frontmatter}

\section{Introduction}\label{sec:intro}

A finite linear space $\mathcal S$ is a finite set of points with
subsets called lines such that any two distinct points lie on exactly
one line. We call $\mathcal S$ nontrivial if it has at least two lines
and every line contains at least three points.

A subgroup of $\Aut(\mathcal S)$ is \emph{line-transitive} if it acts
transitively on the lines. Camina \cite{Camina96} proved that such a group acting
primitively on points has elementary abelian or nonabelian simple socle.
Camina and Praeger \cite{CaminaPraeger} showed that a line-transitive
group acting quasiprimitively on points is affine or almost simple.
In the almost simple case, Camina, Neumann and Praeger \cite{CNP}
classified the actions with alternating socle. For the actions of
$\PSL_2(q)$ and the simple Ree groups $ {}^2G_2(q)$, see
\cite{LiuPSL2}, \cite[Theorem~1]{GillBeitr} and \cite{LiuRee}.
Lee and Verret \cite{LeeVerret} studied the related question of which
regular linear spaces admit a group acting extremely primitively on points.

For an almost simple group $G$ with socle $L=\PSL_3(q)$, Gill reduced
the classification to two possibilities in his thesis
\cite[Theorem~B]{GillThesis} and subsequent paper
\cite[Theorem~A]{GillBeitr}. In the first, $\mathcal S$ is the
Desarguesian projective plane $\PG(2,q)$ and $G$ is doubly transitive on
points. In the second, $L$ is transitive on points but intransitive on
lines, and the stabilizer $L_\alpha$ of a point is isomorphic to
$\PSL_3(Q)$ for a proper subfield $\F_Q$ of $\F_q$. We exclude the
second possibility.

\begin{theorem}\label{thm:main}
Let $q$ be a prime power and let $\mathcal S$ be a nontrivial finite
linear space. If $G\le\Aut(\mathcal S)$ is a line-transitive almost
simple group with socle $L\cong\PSL_3(q)$, then
$\mathcal S\cong\PG(2,q)$ and $G$ acts doubly transitively on points.
\end{theorem}

Write $Q=p^e$ and $q=Q^m$ in the second case. After realizing
$L_\alpha$ as the standard subfield subgroup in Section~\ref{sec:sub},
we identify the points fixed by a Sylow $p$-subgroup $U$ of $L_\alpha$
with the additive quotient $V=\F_q/\F_Q$.
If $p$ did not divide the line size, the normalizer of $U$ would be
transitive on the unordered pairs of $V$. In Section~\ref{sec:fix} we
show that its induced action is too small for this to happen.
The divisibility of the line size by $p$ allows us to find two
transvections in the same line stabilizer whose parameters are $1$ and
a generator of $\F_q^\times$. In Section~\ref{sec:last} we show that
these parameters are incompatible with the field of definition of
the stabilizer.

\section{Subfield subgroups of \texorpdfstring{$\PSL_3(q)$}{PSL(3,q)}}\label{sec:sub}

Throughout this section let $Q=p^e$ and $q=Q^m$, where $p$ is prime,
$e,m\ge1$ and $\gcd(m,6)=1$. In particular, $m>1$ implies $m\ge5$.
Write $L=\PSL_3(q)$ and denote the image of $\SL_3(Q)$ in $L$ by
$S_0$. For an invertible matrix $A$, write $[A]$ for its projective
class. We regard $\PGL_3(x)$ as a subgroup of $\PGL_3(q)$ whenever
$\F_x\subseteq\F_q$. All actions are on the left.

For a positive integer $n$, write $n_p$ for its $p$-part. If $x$ is a
prime power and $d(x)=\gcd(3,x-1)$, then
\begin{equation}\label{eq:orders}
 |\PGL_3(x)|=d(x)|\PSL_3(x)|=x^3(x^3-1)(x^2-1).
\end{equation}
Indeed, counting ordered bases gives the order of $\GL_3(x)$, and the
center of $\SL_3(x)$ consists of the $d(x)$ scalar matrices of determinant
one. In particular, $|L|_p=q^3$ and $|S_0|_p=Q^3$.

We first identify prime divisors that distinguish subfield subgroups
from the other maximal subgroups of $L$.

\begin{lemma}\label{lem:ell}
There is a prime $\ell\ne3$ dividing $Q^2+Q+1$. Every such prime is at
least $7$, and both $Q$ and $q$ have multiplicative order $3$ modulo
$\ell$. If $q$ is a square, there is also a prime $\lambda\ge5$ dividing
$Q+1$, and $\sqrt q$ has multiplicative order $4$ modulo $\lambda$.
\end{lemma}

\begin{proof}
The integer $Q^2+Q+1$ is divisible by $3$ only if $Q\equiv1\pmod3$,
in which case it is congruent to $3$ modulo $9$. Since it exceeds $3$,
it has a prime divisor $\ell\ne3$. As $\gcd(Q-1,Q^2+Q+1)$ divides $3$,
the order of $Q$ modulo $\ell$ is $3$. Thus $3\mid\ell-1$, so
$\ell\ge7$. The order of $Q^m$ is also $3$ since $3\nmid m$.

If $q$ is a square, then so is $Q$ because $m$ is odd. Hence
$3\nmid Q+1$. For even $Q$ the number $Q+1$ is odd, and for odd $Q$
it is greater than $2$ and congruent to $2$ modulo $8$. In either case
it has an odd prime divisor $\lambda\ge5$. Now
$q=Q^m\equiv-1\pmod\lambda$, which proves the last assertion.
\end{proof}

Fix primes $\ell$ and, when $q$ is a square, $\lambda$ as in
Lemma~\ref{lem:ell}.

\begin{lemma}\label{lem:overgroups}
Suppose that $m>1$ and that $K<L$ satisfies $|K|_p\ge Q^3$ and
$\ell\mid |K|$. If $q$ is a square, suppose also that $\lambda\mid |K|$.
Then there are a prime $s$, a subfield $\F_{q_1}$ with $q=q_1^s$, and
$A\in\GL_3(q)$ such that
\[
 [A]K[A]^{-1}\le \PGL_3(q_1)\cap L.
\]
\end{lemma}

\begin{proof}
Let $M$ be a maximal subgroup of $L$ containing $K$. We apply the
classification of maximal subgroups to the inverse image of $M$ in
$\SL_3(q)$ \cite[Tables~8.3 and~8.4]{BHR}. Here $q=p^{em}$ with
$em\ge5$, so the $\mathcal C_6$ entry, which requires $q=p$, and
the entries in class $\mathcal S$, which require $q=p$ or $p^2$, do
not occur.

Since $q$ has order $3$ modulo $\ell$, we have
$\ell\nmid q(q-1)(q+1)$. This rules out the subspace stabilizers
and the orthogonal case, whose orders have no prime divisors outside
those of $q(q-1)(q+1)$. The normalizers of a split torus and of a
Singer cycle have orders dividing $6(q-1)^2$ and $3(q^2+q+1)$,
respectively. Their $p$-parts are at most $3$, whereas
$|K|_p\ge Q^3\ge8$.

In the unitary case $q=r^2$ and $M$ is contained, up to conjugacy, in
$\PGU_3(r)$. Its order therefore divides
\[
 |\PGU_3(r)|=r^3(r^3+1)(r^2-1).
\]
The order of $r$ modulo $\lambda$ is $4$ by Lemma~\ref{lem:ell}.
In particular, $\lambda$ divides neither $r^3+1$ nor $r^2-1$, and
$\lambda\nmid r$. This excludes the unitary case.

Only class $\mathcal C_5$ remains. By the description of this class
in \cite[Definition~2.2.11 and Table~8.3]{BHR}, a change of basis
places the inverse image of $M$ in
$\F_q^\times\GL_3(q_1)$ for some $q=q_1^s$ with $s$ prime.
Passing to projective classes removes the scalar factors, and
$\PGL_3(q)$ normalizes $L$. This gives the required containment.
\end{proof}

\begin{lemma}\label{lem:standard}
Every subgroup of $L$ isomorphic to $\PSL_3(Q)$ is conjugate to $S_0$
in $\PGL_3(q)$.
\end{lemma}

\begin{proof}
We argue by induction on $m$. For $m=1$ the assertion follows from
equality of orders. Suppose that $m>1$ and let $H\le L$ be isomorphic
to $\PSL_3(Q)$. By \eqref{eq:orders}, $H$ is proper, $|H|_p=Q^3$
and $\ell\mid |H|$. When $q$ is a square, $\lambda$ divides $Q^2-1$
and hence $|H|$. After conjugation, Lemma~\ref{lem:overgroups} gives
$H\le\PGL_3(q_1)$, where $q_1=p^f$ and $sf=em$ for a prime $s$.
Since $\PGL_3(q_1)/\PSL_3(q_1)$ is abelian and $H$ is nonabelian
simple, in fact $H\le\PSL_3(q_1)$.

We claim that $e\mid f$. By Zsigmondy's theorem \cite{Zsigmondy},
unless $(p,e)=(2,2)$ there is a prime $\rho$ for which $p$ has
multiplicative order $3e$ modulo $\rho$. Then $\rho\ge7$ and
$\rho\mid Q^3-1$, so $\rho\mid |H|$. Applying \eqref{eq:orders} to
$\PSL_3(p^f)$ gives $3e\mid3f$ or $3e\mid2f$. The latter would imply
$3s\mid2m$, contrary to $3\nmid m$. Thus $e\mid f$.

In the exceptional case $p=e=2$, if $e\nmid f$ then $f$ is odd.
Now $5\mid |H|$ since $Q=4$, but $5$ divides neither $2^{3f}-1$ nor
$2^{2f}-1$ because $2$ has order $4$ modulo $5$. This again contradicts
\eqref{eq:orders}.

Thus $s\mid m$ and $q_1=Q^{m/s}$. By induction on the extension
degree, some element of $\PGL_3(q_1)$ conjugates $H$ to $S_0$.
The same change of basis works over $\F_q$.
\end{proof}

\section{Fixed points and the line size}\label{sec:fix}

Assume from now on that the second case of Gill's theorem
\cite[Theorem~A]{GillBeitr} holds. Thus $L$ is point-transitive and
$L_\alpha=G_\alpha\cap L\cong\PSL_3(Q)$, where $Q=p^e$ and $q=Q^m$
with $m>1$. The subfield iteration at the end of the proof of
\cite[Lemma~27, p.~601]{GillBeitr} gives $\gcd(m,6)=1$. In particular,
$m\ge5$, and we may use the notation and results of Section~\ref{sec:sub}.

By Lemma~\ref{lem:standard}, we may choose the identification of $L$
with $\PSL_3(q)$ so that $L_\alpha=S_0$. The points are then the left
cosets $gS_0$ in $L$, with $\alpha=S_0$. Since $G$ is almost simple,
conjugation embeds $G$ in $\Aut(L)$.

Let $U$ be the projective image of the group of upper unitriangular
matrices over $\F_Q$. It has order $Q^3$, so it is a Sylow $p$-subgroup
of $S_0$. Write $E_{ij}$ for the matrix unit with its nonzero entry in
position $(i,j)$. For $a\in\F_q$ put
\[
 z(a)=[I+aE_{13}],\qquad V=\F_q/\F_Q,\qquad \bar a=a+\F_Q.
\]
Here $V$ is an additive quotient of order $Q^{m-1}$. The elements $z(a)$
centralize $U$ and satisfy $z(a)z(b)=z(a+b)$.

\begin{lemma}\label{lem:fix}
The map $\bar a\mapsto z(a)\alpha$ is a bijection from $V$ to the
set $\Fix(U)$ of points fixed by $U$. Under this identification, every
element of $N_G(U)$ induces a permutation of the form
\[
 \bar a\longmapsto\overline{b+c\,\sigma(a)},\qquad
 b\in\F_q,\quad c\in\F_Q^\times,\quad \sigma\in\Gal(\F_q/\F_p).
\]
In particular, the induced group $N_G(U)^V$ satisfies
\begin{equation}\label{eq:normalizer}
 |N_G(U)^V|\le |V|(Q-1)em.
\end{equation}
\end{lemma}

\begin{proof}
A coset $gS_0$ is fixed by $U$ if and only if $g^{-1}Ug\le S_0$.
In that case $g^{-1}Ug$ and $U$ are Sylow $p$-subgroups of $S_0$,
so $s^{-1}g^{-1}Ugs=U$ for some $s\in S_0$. Hence $gs\in N_L(U)$
represents the same coset as $g$. Conversely, $N_L(U)\alpha$ consists
of fixed points of $U$. This proves $\Fix(U)=N_L(U)\alpha$.

A projective class contains at most one unipotent matrix. Indeed, if
$X=cY$ with both $X$ and $Y$ unipotent, then comparison of their
eigenvalues gives $c=1$. Consequently, if $[A]\in N_{\PGL_3(q)}(U)$,
the matrix $A$ normalizes the upper unitriangular group over $\F_Q$.
The common fixed subspace of this matrix group on
$\F_q^3$ is $\langle e_1\rangle$. On the quotient by this subspace the
common fixed subspace is $\langle e_1,e_2\rangle/\langle e_1\rangle$.
Thus $A$ preserves the corresponding flag. After rescaling, write
\[
 A=\begin{pmatrix}u&s&t\\0&v&w\\0&0&1\end{pmatrix}.
\]
Conjugating $I+E_{12}$ and $I+E_{23}$ by $A$ gives
\[
 I+(u/v)E_{12}-(uw/v)E_{13},\qquad I+vE_{23}+sE_{13},
\]
respectively. Both matrices have entries in $\F_Q$. Hence
$u,v\in\F_Q^\times$ and $s,w\in\F_Q$. With $A_0=A-tE_{13}$ we have
\[
 A=(I+tE_{13})A_0,\qquad A_0\in\GL_3(Q),\qquad
 [A]z(a)[A]^{-1}=z(ua).
\]

If $[A]\in L$, then a scalar multiple of $A$ has determinant one,
so $x=\det A_0=\det A$ is a cube in $\F_q^\times$.
Taking the norm to $\F_Q$ shows that $x^m$ is a cube in $\F_Q^\times$.
Since $\gcd(3,m)=1$, the class of $x$ in
$\F_Q^\times/(\F_Q^\times)^3$ is trivial. Thus $[A_0]\in S_0$ and
$[A]\alpha=z(t)\alpha$. Conversely, every $z(t)$ centralizes $U$.
The points $z(t)\alpha$ and $z(t')\alpha$ coincide exactly when
$z(t-t')\in S_0$, which is equivalent to $t-t'\in\F_Q$ by comparing
the diagonal and $(1,3)$ entries of a representative. This identifies
$\Fix(U)$ with $V$.

By the automorphism theorem for classical groups \cite{Dieudonne},
the automorphism of $L$ induced by $g\in N_G(U)$ has the form
$\tau^\epsilon\circ\sigma\circ\iota_B$, where $\iota_B$ denotes
conjugation by $[B]\in\PGL_3(q)$,
$\sigma\in\Gal(\F_q/\F_p)$ acts on entries, and
$\epsilon\in\{0,1\}$. Here $\tau$ is inverse transpose followed by
conjugation by the antidiagonal permutation matrix. Both $\tau$ and
$\sigma$ normalize $U$, so $[B]$ also normalizes $U$. By the preceding
calculation, $[B]z(a)[B]^{-1}=z(ua)$ for some $u\in\F_Q^\times$.
Since $\tau(z(a))=z(-a)$ and $\sigma$ preserves $\F_Q$, we obtain
$gz(a)g^{-1}=z(c\sigma(a))$ with $c=(-1)^\epsilon\sigma(u)\in\F_Q^\times$.
Since $g\alpha$ is fixed by $U$, we can write $g\alpha=z(b)\alpha$. Thus
\[
 g(z(a)\alpha)=(gz(a)g^{-1})(g\alpha)=z(b+c\sigma(a))\alpha.
\]
There are $|V|$ possible translation classes, $Q-1$ possible scalars and
$em$ field automorphisms. This proves \eqref{eq:normalizer}.
\end{proof}

Let $k$ denote the common line size, which exists by line transitivity.
For a line $\Lambda$, let $L_\Lambda$ denote its setwise stabilizer in
$L$. If $\Lambda$ contains two distinct points of $V$, then
$U\le L_\Lambda$ by uniqueness of the line joining them. The nontrivial
$U$-orbits on $\Lambda$ have lengths divisible by $p$, so
\begin{equation}\label{eq:congruence}
 |\Lambda\cap V|\equiv k\pmod p
 \qquad\text{whenever }|\Lambda\cap V|\ge2.
\end{equation}

To study the intersection, put $h=[\diag(-1,-1,1)]\in S_0$ and $R_a=z(a)h$.
Since $h^2=1$ and $hz(a)h^{-1}=z(-a)$, the element $R_a$ induces
$x\mapsto\bar a-x$ on $V$ and $R_aR_b=z(a-b)$ in $L$. These identities
also hold in characteristic two, when $h=1$.

\begin{lemma}\label{lem:three}
Let $X=\Lambda\cap V$ for a line $\Lambda$. If $|X|\ge3$, then
$z(a-b)\in L_\Lambda$ whenever $\bar a,\bar b\in X$. Moreover, $X$ is a
coset of an additive subgroup of $V$, so $|X|$ is a power of $p$.
\end{lemma}

\begin{proof}
If $\bar a=\bar b$, then $z(a-b)\in U\le L_\Lambda$.
If $\bar a\ne\bar b$, choose $\bar c\in X\setminus\{\bar a,\bar b\}$.
The element $R_{a+c}$ interchanges $\bar a$ and $\bar c$, and
$R_{b+c}$ interchanges $\bar b$ and $\bar c$. Both preserve $\Lambda$
by uniqueness of the joining line. Their product is $z(a-b)$.

Let $W$ be the additive subgroup of $V$ generated by $X-X$. Each
difference in $X-X$ therefore defines a translation preserving $X$,
and so does every element of $W$. For any $x_0\in X$, we have
$x_0+W\subseteq X$ and $X-x_0\subseteq W$. Thus $X=x_0+W$.
\end{proof}

\begin{lemma}\label{lem:pdivides}
The characteristic $p$ divides the line size $k$.
\end{lemma}

\begin{proof}
Let $v$ be the number of points, $r$ the number of lines through each
point and $t$ the number of $L$-orbits on lines. Since $L\unlhd G$
and $G$ is line-transitive, all these orbits have the same size.
For an orbit $\mathcal O$, point transitivity of $L$ implies that the
number $n$ of lines of $\mathcal O$ through a point is independent of
the point. Counting incidences gives $vn=k|\mathcal O|$, so $n$ is also
independent of $\mathcal O$ and $r=tn$.

We have $v=|L:S_0|$ and $v_p=q^3/Q^3>1$. As $v-1=r(k-1)$,
it follows that $p\nmid r$, and hence $p\nmid n$. For
$\Lambda\in\mathcal O$, the equalities
$|\mathcal O|=|L:L_\Lambda|$ and $vn=k|\mathcal O|$ now give
\begin{equation}\label{eq:stabilizer}
 n|L_\Lambda|=k|S_0|,\qquad |L_\Lambda|_p=Q^3 k_p.
\end{equation}

Suppose that $p\nmid k$. Every line joining two points of $V$ meets
$V$ in exactly two points. Indeed, if it met $V$ in at least three
points, Lemma~\ref{lem:three} would make the intersection size a
positive power of $p$, contradicting \eqref{eq:congruence}.

Take any two unordered pairs of distinct points of $V$, and let
$\Lambda_1,\Lambda_2$ be their respective joining lines. Choose $g\in G$
with $g\Lambda_1=\Lambda_2$. Then $U$ and $gUg^{-1}$ are subgroups
of $L_{\Lambda_2}$, since $L\unlhd G$. Both are Sylow $p$-subgroups
by \eqref{eq:stabilizer}. There is therefore an $x\in L_{\Lambda_2}$
such that $xg\in N_G(U)$. This element maps $\Lambda_1$ to $\Lambda_2$
and preserves $V$, so it maps the first pair to the second.

Transitivity on unordered pairs and \eqref{eq:normalizer} imply
\[
 \binom{|V|}{2}\le |V|(Q-1)em,\qquad
 \frac{Q^{m-1}-1}{Q-1}\le 2em.
\]
On the other hand, $Q\ge2^e\ge2e$ and $m\ge5$, so
\[
 \sum_{i=0}^{m-2}Q^i
 \ge 1+Q+(m-3)Q^2
 \ge 1+2e+4e(m-3)>2em.
\]
This contradiction proves the lemma.
\end{proof}

\section{The field of definition of a line stabilizer}\label{sec:last}

We first show that the prime divisors in Lemma~\ref{lem:overgroups}
occur in the order of every line stabilizer in $L$.

\begin{lemma}\label{lem:primes}
For every line $\Lambda$, we have $\ell\mid |L_\Lambda|$. If $q$ is a
square, then also $\lambda\mid |L_\Lambda|$.
\end{lemma}

\begin{proof}
If $H\le S_0$ and $g\in C_L(H)\setminus S_0$, then $H$ fixes the
distinct points $\alpha$ and $g\alpha$. Hence $H$ stabilizes their
joining line. Since $G$ is line-transitive and normalizes $L$, the
subgroups $L_\Lambda$ are conjugate under $G$. Thus for each prime
it suffices to find one such $H$ whose order is divisible by that prime.

View $\F_{Q^3}$ as a three-dimensional vector space over $\F_Q$.
Multiplication by an element of $\F_{Q^3}^\times$ has determinant
equal to its norm over $\F_Q$. The norm-one elements therefore give
a cyclic subgroup of $\SL_3(Q)$ of order $Q^2+Q+1$. Its scalar
subgroup has order $d(Q)$, so its projective image in $S_0$ contains
a subgroup $C$ of order $\ell$.

Since $\gcd(3,m)=1$, the fields $\F_{Q^3}$ and $\F_q$ are linearly
disjoint over $\F_Q$. Extending scalars gives
$\F_{Q^3}\otimes_{\F_Q}\F_q\cong\F_{q^3}$. Thus the matrices defining
$C$ commute with all multiplication maps on $\F_{q^3}$. In particular,
the projective image of the norm-one group for $\F_{q^3}/\F_q$ lies in
$C_L(C)$. As $q\ge Q^5$ and $Q\ge2$, we have
\[
 |C_L(C)|\ge\frac{q^2+q+1}{d(q)}
 >\frac{Q^{10}}{3}>Q^8>|S_0|.
\]
Taking $H=C$ now proves the assertion for $\ell$.

Suppose that $q$ is a square. Let $H$ be the projective image of the
matrices $\diag(B,1)$ with $B\in\SL_2(Q)$. The scalar kernel is trivial,
so $|H|=Q(Q^2-1)$ is divisible by $\lambda$. If $\theta$ generates
$\F_q^\times$, then
\[
 g=[\diag(\theta,\theta,\theta^{-2})]\in C_L(H).
\]
If $g\in S_0$, the ratio of its first and last diagonal entries would
give $\theta^3\in\F_Q^\times$. This would imply $q-1\mid3(Q-1)$,
impossible since $q\ge Q^5$. Hence $g\notin S_0$, as required.
\end{proof}

\begin{proof}[\bf{Proof of Theorem~\ref{thm:main}}]
Let $a$ generate $\F_q^\times$. Since $a\notin\F_Q$, the points
$\alpha$ and $z(a)\alpha$ are distinct by Lemma~\ref{lem:fix}.
Let $\Lambda$ be their joining line and set $K=L_\Lambda$.
Both points are fixed by $U$, so $U\le K$ and in particular $z(1)\in K$.

We claim that $z(a)\in K$ as well. If $p=2$, then $z(a)^2=1$ and
$z(a)$ interchanges the two points. If $p$ is odd,
Lemma~\ref{lem:pdivides} and \eqref{eq:congruence} give
$|\Lambda\cap V|\equiv k\equiv0\pmod p$. The intersection contains
$\bar 0$ and $\bar a$, so it has at least $p\ge3$ elements.
Lemma~\ref{lem:three} applied to $\bar a$ and $\bar 0$ gives $z(a)\in K$.

The line $\Lambda$ is a proper subset of the point set, since the
linear space is nontrivial. Point transitivity of $L$ therefore gives
$K<L$. As $|K|_p\ge |U|=Q^3$, Lemmas~\ref{lem:primes}
and~\ref{lem:overgroups} yield a proper subfield $\F_{q_1}$ of $\F_q$
and a matrix $A\in\GL_3(q)$ with $[A]K[A]^{-1}\le\PGL_3(q_1)$.
Putting $B=AE_{13}A^{-1}$, we obtain
\[
 [I+B],\ [I+aB]\in\PGL_3(q_1).
\]

The entrywise $q_1$-power Frobenius fixes each of these projective
classes. It also preserves unipotence. By uniqueness of the unipotent
representative, as in the proof of Lemma~\ref{lem:fix}, Frobenius fixes
the matrices $I+B$ and $I+aB$ themselves. Thus both $B$ and $aB$ have
entries in $\F_{q_1}$. Since $B\ne0$, we may choose an entry
$B_{ij}\ne0$ and recover
\[
 a=\frac{(aB)_{ij}}{B_{ij}}\in\F_{q_1}.
\]
This contradicts the choice of $a$ as a generator of $\F_q^\times$.
The second case of Gill's theorem is therefore impossible, and the
first gives the conclusion.
\end{proof}

\section*{Funding}

This work was supported by the National Natural Science Foundation of
China [grant number 12671026].

\section*{Declaration of competing interests}

The authors declare that they have no known competing financial interests
or personal relationships that could have appeared to influence the work
reported in this paper.

\section*{Data availability}

No datasets were generated or analyzed in this theoretical study.

\section*{Declaration of generative AI and AI-assisted technologies in the manuscript preparation process}

The initial draft was written independently by the two authors. Before submission, the authors used OpenAI Codex (GPT-6) for checking and language polishing; all changes were reviewed and approved by the authors, who take full responsibility for the content.


\end{document}